\documentclass[DIV=12,10pt]{scrartcl}

\usepackage{xcolor}
\usepackage{hyperref}
\usepackage{amsmath,amsthm,amsfonts,amssymb}
\usepackage{graphicx}
\usepackage{mathdots}
\usepackage{mathtools}
\usepackage{booktabs}
\usepackage{enumitem}
\usepackage{rotating}
\usepackage{caption}
\usepackage{afterpage}
\usepackage{stackengine}
\usepackage[capitalize,nameinlink]{cleveref}

\hypersetup{
  pdfauthor={Andrei Smolensky},
  pdftitle={Unitruangular modular diameter},  
  colorlinks=true,
  urlcolor=blue!90!black,
  linkcolor=blue!90!black,
  citecolor=blue!90!black}

\usepackage[backgroundcolor=white,linecolor=lightgray]{todonotes}

\newtheorem{theorem}{Theorem}
\newtheorem*{theorem*}{Theorem}
\newtheorem{lemma}{Lemma}
\newtheorem{proposition}{Proposition}
\newtheorem{corollary}{Corollary}
\newtheorem*{corollary*}{Corollary}
\theoremstyle{definition}
\newtheorem{definition}{Definition}
\newtheorem*{definition*}{Definition}
\newtheorem{remark}{Remark}
\newtheorem*{remark*}{Remark}

\crefname{equations}{Eqs.}{Eqs.}
\Crefname{equations}{Equations}{Equations}
\creflabelformat{equations}{#2\textup{(#1)}#3}

\crefname{inequality}{Ineq.}{Ineqs.}
\Crefname{inequality}{Inequality}{Inequalities}
\creflabelformat{inequality}{#2\textup{(#1)}#3}

\newcommand{\ubr}[1]{\underbracket[\fontdimen8\textfont3]{#1}}

\newsavebox{\slantedlabelbox}
\newlength{\slantedlabelshift}
\newcommand{\slantedlabel}[1]{%
	\sbox{\slantedlabelbox}{#1}%
	\settowidth{\slantedlabelshift}{%
		\rotatebox[origin=bl]{45}{\vphantom{\usebox{\slantedlabelbox}}}%
	}%
	\rlap{%
		\kern-\slantedlabelshift
		\rotatebox[origin=bl]{45}{\usebox{\slantedlabelbox}}%
	}%
}
\newcommand{\rightslantedlabel}[1]{%
	\llap{\rotatebox[origin=bl]{45}{#1}}%
}

\newcommand{\daggersup}{{\mathrlap{\,\dagger}}}

\newcommand{\zmz}{\mathbb{Z}/m\mathbb{Z}}

\newcommand{\utup}{\mathbf{u}}
\newcommand{\ztup}{\mathbf{0}}

\title{Diameters of unitriangular groups \\ over residue class rings}
\author{Andrei Smolensky \thanks{Neapolis University Pafos, Cyprus \\ \texttt{andrei.smolensky@gmail.com}}}

\begin{document}
\maketitle

\begin{abstract}
In~1993, J.~Ellenberg proved that the number of matrices of the form $I\pm E_{i,i+1}$ required to express every unitriangular matrix of size $n+1$ over $\mathbb{F}_p$ is~$\Theta(np+n^2\log p)$. Numerical evidence obtained by the CayleyPy project lead to a conjecture that, working over $\mathbb{Z}/m\mathbb{Z}$ for sufficiently large $m$, this number is exactly $n\cdot\lfloor m/2\rfloor$. This conjecture is proved in the present paper.
\end{abstract}


\section*{Introduction}

Elementary root transvections (or simply root elements) are matrices $x_{i,j}(\xi) = I+\xi E_{i,j}$. Here we focus on those corresponding to the fundamental roots, and with parameter equal to $1$. We denote them by $x_i = x_{i,i+1}(1)$, $i=1,\ldots,n-1$. In what follows, we will refer to the indices of these generators as \emph{colors}. We shall also denote $d=n-1$.

Denote $U_k = \langle x_{ij}(\xi) \mid j-i \geqslant k \rangle$. In particular, $U_1=U=U(n,\zmz)$. Note that $U_k\triangleleft U$. Note that $|U_k| = m^{r_k}$, where $r_k = \#\{(a,b) \mid b-a\geqslant k\}$.

The goal of the present paper is to calculate the diameter of the Cayley graphs of $U$ relative to $x_1,\ldots,x_d$ (note that $U=\langle x_1,\ldots,x_d\rangle$).

We use the notation $q=\lfloor m/2\rfloor$ throughout. The main goal of the present paper is to prove the following
\begin{theorem}
	\label{thm:u-diameter-vague}
	Given $n\geqslant 2$, one has $\operatorname{diam} U(n,\zmz) = dq = (n-1)\lfloor m/2 \rfloor$ for all sufficiently large $m$.
\end{theorem}
Specific meaning of ``sufficiently large $m$'' is discussed in \cref{sec:m-starting}.

This result strengthens and generalizes the earlier theorem of J.~Ellenberg~\cite{EllenbergSharpDiameterBound}, (see also~\cite{EllenbergTymoczkoSharpDiameterBound}, which extends it to all classical groups). The assertion of~\cref{thm:u-diameter-vague} was conjectured based on the computational evidence obtained by CayleyPy project~\cite[Conjecture~8]{CayleyPyGrowth}.

In \cref{sec:fixed-m-asymptotics} we discuss the asymptotic behavior of diameters when $m$ is fixed and $n$ grows.

All results are supplemented with Lean formalization\footnote{\url{https://github.com/special-linear/unitriangular_modular}}.

\section{Proof of the main theorem}
\label{sec:main}

\begin{remark} \label{remark:abelianization-bound}
	The abelianization $U_\mathrm{ab} \cong (\zmz)^d$ is generated by the images of $x_i$, and its diameter is exactly $qd$, which provides a lower bound for the diameter of $U$.
\end{remark}

To prove that it is also an upper bound, we proceed as follows. We see that the first superdiagonal, that is, $U_1/U_2 = U_\mathrm{ab}$, is controlled by the raw counts of the generators and their inverses in the representing word. The second superdiagonal (or $U_2/U_3$) is controlled by the ordering of the letters in that word. We thus aim to build a universal gadget that would allow to cover $U_3$, and then correct it to get the required entries on the first two superdiagonals. The gadget will be built in such a way that its parameters will allow us to not break any of the three parts while controlling the others.

\subsection{Basic building blocks}
\begin{definition}
	Given a word $W = x_{c_1}^{\varepsilon_1}\ldots x_{c_s}^{\varepsilon_s}$, where $\varepsilon_i = \pm 1$, denote, for each color $c=1,\ldots,d$, its \emph{literal inventory} and its \emph{net inventory} as
	\[
	\lambda_c(W) = \#\{r\mid c_r=c\}, \qquad \nu_c(W) = \sum_{r\colon c_r=c} \varepsilon_r.
	\]
\end{definition}
Note that $W_{c,c+1} = \nu_c(W)$ and that $W_{c,c+2} = \sum_{\substack{r<t \\ c_r=c,\ c_t=c+1}} \varepsilon_r \varepsilon_t$.
\begin{definition}
	Denote, for $k\geqslant1$, $\Phi_k = \big\{ (i,j) \mid j-i\geqslant k \big\}$, the set of roots of height at least $k$. In particular, $\Phi_k = \{ (i,j) \mid j=k+1,\ldots,n,\ i=1,\ldots,j-k \}$ and $|\Phi_k|=r_k$. Note that $\Phi_3=\varnothing$ for $d=2$.
\end{definition}

\begin{definition}
	Fix a root $(i,j)$ and an integer $M\geqslant 0$. A \emph{capacity-$M$ selector} for this root is a family of positive words $A_0,A_1,\ldots,A_M$ such that
	\begin{enumerate}
		\item all $A_u$ have exactly the same literal inventory;
		\item $A_u A_0^{-1} = x_{ij}(u)$ for every $u=0,\ldots,M$.
	\end{enumerate}
	The word $A_0$ is called the \emph{baseline}.
	
	We also say that the selector is of height $k$ if the corresponding root has height $j-i=k$.
\end{definition}

\begin{lemma}\label{lemma:binary-selector}
	Let $a,b\geqslant1$ and $C\geqslant0$ be integers such that $ab\geqslant C$. There exists a capacity $C$ selector for $(i,i+2)$ whose net inventory on colors $(i,i+1)$ is $(a,b)$.
\end{lemma}
\begin{proof}
Consider a positive word with $a$ copies of $x_i$ and $b$ copies of $x_{i+1}$. Its value in position $(i,i+2)$ is the number of pairs in which a copy of $x_i$ comes before a copy of $x_{i+1}$.
	
Every integer $u\in[0,ab]$ appears as such a value in some such word. Indeed, write $u=tb+r$, where $0\leqslant r<b$. If $t=a$ (i.e. $u=ab$), take $A_{ab} = x_i^a x_{i+1}^b$. If $t<a$, consider
\[ A_u = x_i^{t}\ x_{i+1}^{b-r}\ x_i\ x_{i+1}^r\ x_i^{a-t-1}. \]
The number of occurrences of $x_i$ before $x_{i+1}$ is $t(b-r+r)+1\cdot r = tb+r = u$. In particular, the baseline is $A_0 = x_{i+1}^b x_i^a$.

In the $3\times 3$ matrices, the selector condition becomes
\[
A_u A_0^{-1} = 
\begin{pmatrix}
	1 & a & u \\ & 1 & b \\ & & 1
\end{pmatrix}
\begin{pmatrix}
	1 & -a & ab \\ & 1 & -b \\ & & 1
\end{pmatrix}
=
\begin{pmatrix}
	1 & & u \\ & 1 & \\ & & 1
\end{pmatrix}
= x_{i,i+2}(u).
\qedhere
\]
\end{proof}

\begin{definition}
	Define
	\[
	\mathcal{B}(C) = \begin{cases}
		\big\{(0,0)\big\}, & C = 0, \\
		\big\{ (a,b)\in\mathbb{Z}_{>0}^2 \mid ab\geqslant C \text{ and $(a,b)$ is coordinate-wise minimal} \big\}, & C > 0.
	\end{cases}
	\]
	It is a finite set since every minimal pair has $a,b\leqslant C$
\end{definition}

\begin{lemma}\label{lemma:selector-lift-right}
	Let $d\geqslant 3$ and $i=1,\ldots,d-2$.
	Suppose $A_0,\ldots,A_C$ is a height-$2$ selector on colors $i,i+1$ with inventory $(a,b)$. Let $t\geqslant 1$, denote  $z=x_{i+2}^t$ and $R_u = A_u z A_{C-u}$ for $u=0,\ldots,C$. Then $R_0,\ldots,R_C$ have common inventory $(2a,2b,t)$ and satisfy $R_uR_0^{-1} = x_{i,i+3}(tu)$.
\end{lemma}
\begin{proof}
Denote $X(u) = x_{i,i+2}(u)$, so that the selector property gives $A_u = X(u)A_0$ and $A_{C-u}A_C^{-1} = X(C-u)X(-C)=X(-u)$.

Since $X(u)$ is central in $\langle x_i,x_{i+1} \rangle$, to which $A_0$ belongs,
\begin{align*}
	R_uR_0^{-1} & = A_uzA_{C-u} \cdot A_C^{-1} z^{-1} A_0^{-1} \\
	& = X(u)A_0z X(-u) z^{-1} A_0^{-1} \\
	& = A_0 [X(u),z] A_0^{-1} = A_0 x_{i,i+3}(ut) A_0^{-1} = x_{i,i+3}(ut). \qedhere
\end{align*}
\end{proof}

\begin{definition}
	We say that the family of words with the above property is a selector with multiplier $t$.
\end{definition}

\begin{remark}\label{remark:selector-lift-left}
	Similarly, if $A_0,\ldots,A_C$ is a selector in $i+1,i+2$ with inventory $(b,a)$, $L_u = A_{C-u} x_i^t A_u$ is also a selector on $i,i+1,i+2$ with inventory $(t,2b,2a)$ and multiplier $t$.
\end{remark}

We are now combining the selectors constructed above into a more flexible height-$3$ selector with smaller inventory.

Fix now some $M\geqslant 1$ and $s=1,\ldots,M$. Denote $K=\lfloor M/s \rfloor$. Choose $(a,b)\in\mathcal{B}(K)$. Choose also $(p,r)\in\mathcal{B}(s-1)$ if $s>1$, otherwise set $(p,r)=(0,0)$.

Let $P$ be a multiplier-$s$ lift of a capacity-$K$ binary selector, with input inventory $(a,b)$ for a right lift (\cref{lemma:selector-lift-right}) and $(b,a)$ for a left lift (\cref{remark:selector-lift-left}). If $s>1$, let $Q$ be a multiplier-$1$ lift of a capacity-$(s-1)$ binary selector, with input inventory $(p,r)$ for a right lift and $(r,p)$ for a left lift.


For $u=0,\ldots,M$ write $u = s \alpha + \beta$, $0\leqslant \alpha\leqslant K$, $0\leqslant \beta<s$. If $s>1$, set $R_u = P_\alpha Q_\beta$ (otherwise $R_u=P_u$). In this case one has
\begin{align*}
	R_u R_0^{-1} & = P_\alpha \cdot Q_\beta Q_0^{-1} \cdot P_0^{-1} \\
	& = x_{i,i+3}(\beta)\cdot P_\alpha P_0^{-1} \\
	& = x_{i,i+3}(\beta) x_{i,i+3}(s\alpha) = x_{i,i+3}(u).
\end{align*}
If $s=1$, then $R_u = P_u$, and the multiplier-$1$ property of $P$ gives $R_uR_0^{-1} = P_uP_0^{-1} = x_{i,i+3}(u)$.
We thus arrive at the following result.
\begin{corollary}
	\label{result:selector-3-compound}
	$R_u$ is a capacity-$M$ selector of height $3$.
\end{corollary}

The inventory of the resulting selector depends on whether the right or left lifts are chosen for $P$ and for $Q$. The four possible choices give the following inventories (here $\epsilon=[s>1]$):
\begin{align*}
&	v_\mathrm{RR} = \big( 2(a+p), 2(b+r), s+\epsilon \big), \\
&	v_\mathrm{RL} = \big( 2a+\epsilon, 2(b+r), s+2p \big), \\
&	v_\mathrm{LR} = \big( s+2p, 2(b+r), 2a+\epsilon \big), \\
&	v_\mathrm{LL} = \big( s+\epsilon, 2(b+r), 2(a+p) \big).
\end{align*}
Denote by $\mathcal{P}_3(M)$ the coordinate-wise Pareto frontier of all such vectors over all choices of $s,a,b,p,r$.

\subsection{Covering $U_3$}
Suppose that $d\geqslant 3$.

Choose, for every root $(i,j)\in\Phi_3$, a capacity-$(m-1)$ height-$3$ selector $A_0^{ji},A_1^{ji},\ldots,A_{m-1}^{ji}$ on the colors $i,i+1,i+2$ (these are the selectors for roots of height $3$ only, but indexed by all roots of height at~least~$3$). In particular, $A_u^{ji} (A_0^{ji})^{-1} = x_{i,i+3}(u)$.

For $j\geqslant 5$, define $C_j = x_{j-1} x_{j-2}\ldots x_4$, and set $C_4=I$. Note that, as matrices, $C_j = I+Z_j$, where $Z_j=\sum_{r=4}^{j-1} E_{r,r+1}$, hence $C_j^{-1} = I-Z_j+Z_j^2-\ldots + (-1)^{j-4} Z_j^{j-4}$. In particular, $(C_j^{-1})_{r,j} = (-1)^{j-r}$ for $r=4,\ldots,j$.

Given a parameter tuple $\utup = (u_{j,i})_{(i,j)\in\Phi_3}\in (\zmz)^{r_3}$, define the reservoir word
\[
R_\utup = \prod_{j=4}^n \Big( C_j \cdot A_{u_{j,1}}^{j,1} A_{u_{j,2}}^{j,2} \ldots A_{u_{j,j-3}}^{j,j-3}. \Big)
\]
$R_\ztup$ stands for the reservoir word with all the parameters set to $0$.

In case $d=2$, define $R_\utup = 1$.

We are now going to prove that this parametrized word serve as a selector for all roots in $\Phi_3$, that is, $\big\{ R_\utup R_\ztup^{-1} \mid \utup\in (\zmz)^{r_3} \big\} = U_3$. This is only non-trivial for $d\geqslant 3$.

We start with the following technical result.
\begin{lemma}
	Let $B_1,\ldots,B_s$ and $Q_1,\ldots,Q_s$ be some group elements (``blocks'' and ``baselines''). Denote $D_r = B_r Q_r^{-1}$, $g_{r-1}=Q_1Q_2\ldots Q_{r-1}$ and $g_0=I$. Then
	\[
	(B_1 \ldots B_s)(Q_1 \ldots Q_s)^{-1} = \prod_{r=1}^s g_{r-1} D_r g_{r-1}^{-1}.
	\]
\end{lemma}
\begin{proof}
	Note that $g_{r-1}^{-1} g_r = Q_r$, so the product on the right hand side is
	\[
	D_1 Q_1 D_2 Q_2 D_3 Q_3 \ldots D_s g_{s-1}^{-1} = B_1 B_2 \ldots B_s g_s^{-1},
	\] which is exactly the product on the left-hand side.
\end{proof}

Apply this to the factors of the form $A_{u_{j,i}}^{j,i}$ and $C_j$ appearing in the definition of $R_\utup$ as blocks with baselines $A_{0}^{j,i}$ and $C_j$, respectively. For a selector occurrence $(j,i)$ denote by $g_{j,i}$ the fixed baseline prefix immediately before that, that is,
\[
g_{j,i} = {\ubr{\prod_{t=4}^{j-1} \Big( C_t\cdot A_0^{t,1} A_0^{t,2}\ldots A_0^{t,t-3} \Big)}_{P_{<j}}} \times C_j \times \ubr{A_0^{j,1} A_0^{j,2} \ldots A_0^{j,i-1} \vphantom{\prod_{i=4}}}_{B_{j,<i}}.
\]
Since $C_j$ are their own baseline, the corresponding terms vanish in the right hand side of the telescopic identity, while the selector terms leave the root elements, thus
\begin{equation}
	\label{eq:reservoir_word}
	R_\utup R_\ztup^{-1} = \prod_{(j,i)} (I+u_{j,i}V_{j,i}),
\end{equation}
where $V_{j,i} = g_{j,i} E_{i,i+3} g_{j,i}^{-1}$ and the product is taken in lexicographic order (increasing $j$, then increasing $i$).

Let us now investigate the distribution of non-zero entries in $V_{j,i}$.

Every factor in $P_{<j}$ uses colors at most $j-2$, and since each if $x_i^{\pm1}$ with $i\leqslant j-2$ fixes the standard basis vector $e_j$, so does $P_{<j}^{-1}$.

Every factor in $B_{j,<i}$ only uses colors at most $i+1$, so its non-identity part lies entirely in the first $i+2$ rows and columns, so $e_{i+3}^\top B_{j,<i}^{-1} = e_{i+3}^\top$.

Combining these two observations, one gets that
\[
(g_{j,i}^{-1})_{i+3,j} = e_{i+3}^\top B_{j,<i}^{-1} C_j^{-1} P_{<j}^{-1} e_j = (C_j^{-1})_{i+3,j} = (-1)^{j-i-3}.
\]
On the other hand, $(V_{j,i})_{a,b} = (g_{j,i})_{a,i} (g_{j,i}^{-1})_{i+3,b}$. Since $g_{j,i}$ is upper-triangular, the first factor can be non-zero only for $a\leqslant i$.
All factors in $g_{j,i}$ are supported in the first $j$ rows and columns, so the second factor can be non-zero only if $b\leqslant j$. One also sees that
\[
(V_{j,i})_{i,j} = (g_{j,i})_{i,i} (g_{j,i}^{-1})_{i+3,j} = (-1)^{j-i-3}.
\]
In other words, $V_{j,i}$ has a unit in position $(i,j)$, and other non-zero entries are all located above and to left from it. Moreover, $I+\xi V_{j,i} \in U_3$.

\begin{lemma}\label{lemma:reservoir-surjective}
	The mapping $\utup \mapsto R_\utup R_\ztup^{-1}\colon (\zmz)^{r_3} \to U_3$ is surjective.
\end{lemma}
\begin{proof}
In case $d=2$ both sets are singletons, and the claim is trivial. Suppose that $d\geqslant 3$.
Denote
\[
	Y_{j,i}(u) = I+uV_{j,i}, \qquad \text{so that} \qquad Y_{j,i}(u)^{-1} = Y_{j,i}(-u) = I-uV_{j,i}.
\]
$AY_{j,i}(-u)$ differs from $A$ only in positions $(s,t)$ with $s\leqslant i$, $t\leqslant j$. Indeed, $AY_{j,i}(-u)-A = -uAV_{j,i}$. Moreover, since multiplication by $A\in U_3$ on the left does not change the lowest non-zero row, $(-uAV_{j,i})_{i,j} = \pm u$, hence a suitable choice of $u$ eliminates the $(i,j)$ entry. Thus one can consider a sequence of such transformations which eliminate some entry, but otherwise only affect entries above of and to the left from it. If one starts with the entry $(n-3,n)$ in the lower right corner and works their way up the last column, then proceeds with the second-to-last column, and so on, one gets
\[
A \cdot Y_{n,n-3}(*) Y_{n,n-4}(*) \ldots Y_{n,1}(*) Y_{n-1,n-4}(*) \ldots Y_{4,1}(*) = I.
\]
Inverting the product, we get $A=R_\utup R_\ztup^{-1}$ for some choice of $\utup$.
\end{proof}
\begin{remark}
	The mapping is in fact bijective, because $|U_3| = m^{r_3}$.
\end{remark}

\subsection{Reservoir inventory}

The reservoir words $R_\utup$ are built from a sequence of selectors, each having a fixed literal inventory. Thus the literal inventory of $R_\utup$ does not depend on the choice of the parameters $\utup$. Let us now quantify it.

A selector $A^{j,i}_*$ is supported on three consecutive colors $i, i+1, i+2$, where $i=1,\ldots,d-2$. The values of $j$ that appear for a given value of $i$ are $i+3,\ldots,n$, so $\rho_i=d-i-1$ in total. Each such selector can be chosen independently to have any inventory vector $v=(v_1,v_2,v_3)\in\mathcal{P}_3(m-1)$. For each $i$ and each possible inventory vector $v$, let $z_{i,v}$ denote the number of occurring selectors on $i,i+1,i+2$ with inventory $v$. These numbers satisfy
\begin{equation}
	\label{eq:selector-occurrence-numbers}
	z_{i,v}\in\mathbb{Z}_{\geqslant 0}, \qquad
	\sum_{v\in\mathcal{P}_3(m-1)} z_{i,v} = \rho_i
\end{equation}

Fix now a color $c$. A selector on $i,i+1,i+2$ uses $c$ if $c-2\leqslant i \leqslant c$, which happens for $i \in \big[ \max(1,c-2), \min(c,d-2) \big]$. If the selector has inventory $v=(v_1,v_2,v_3)$, then its contribution to the color $c$ is $v_{c-i+1}$. Therefore the total contribution of all selectors to $c$ is
\begin{equation}
	\label{eq:selector_color_contribution}
	\sum_{i=\max(1,c-2)}^{\min(c,d-2)} \sum_{v\in\mathcal{P}_3(m-1)} z_{i,v} v_{c-i+1}.
\end{equation}

The $C_j$ factors (for $j=4,\ldots,n$) contain one letter of color $c$ each when $4\leqslant c \leqslant j-1$. The total contribution to color $c$ of these terms is
\begin{equation}
	\label{eq:carrier_color_contribution}
	\kappa_c = \begin{cases}
		0, & c\leqslant 3, \\
		n-c, & c\geqslant 4.
	\end{cases}
\end{equation}

The literal inventory of the reservoir word $R_\utup$ is $(H_1,\ldots,H_d)$, where, in case $d\geqslant 3$,
\begin{equation}
	\label{eq:reservoir-literal-inventory}
	H_c = \kappa_c + \sum\nolimits_{i=\max(1,c-2)}^{\min(c,d-2)} \sum\nolimits_{v\in\mathcal{P}_3(m-1)} z_{i,v} v_{c-i+1}.
\end{equation}
In case $d=2$ the interval $[1,d-2]$ is empty, and $\kappa_c = 0$, so $H_1=H_2=0$ (consistently with $R_\utup = 1$).


The reservoir $R_\utup$ constructed so far is positive.

\begin{lemma}\label{lemma:signed-selector}
	Given a selector $A_0,\ldots,A_M$ on colors $i,\ldots,i'$ and a sequence of signs $\sigma_i,\ldots,\sigma_{i'}=\pm 1$, swap all occurrences of $x_j$ with $x_j^{\sigma_j}$. After a suitable reordering, the resulting signed words satisfy the selector properties, with the first word of the reordered list as the baseline.
\end{lemma}
\begin{proof}
Extend the signs choice to $\sigma_1,\ldots,\sigma_d$ with $1$'s, then set $\delta_1=1$ and $\delta_{c+1}=\delta_c\sigma_c$, and denote $\Delta=\operatorname{diag}(\delta_1,\ldots,\delta_n)$. The conjugation map $\varphi(g) = \Delta g \Delta^{-1}$ is an automorphism of $U$, and $\varphi(x_c) = x_c^{\sigma_c}$. More generally, $\varphi\big( x_{i,j}(\xi)\big) = x_{i,j} \big( \xi\cdot \prod_{c=i}^{j-1} \sigma_c \big)$. Then
\[
\varphi(A_u) \varphi(A_0)^{-1} = \varphi(A_u A_0^{-1}) = \varphi(x_{i,i'+1}(u)) = x_{i,i'+1}\big( u\cdot\prod \sigma_c \big).
\]
This produces a (signed) selector with multiplier $\varepsilon=\pm1$. Write $B_u = \varphi(A_u)$. If $\varepsilon=1$, use the original order. If $\varepsilon=-1$, reverse the list. Its baseline is $B_M$, and
\[
	B_{M-u}B_M^{-1} = x_{i,i'+1}\big( -(M-u)+M \big) = x_{i,i'+1} (u).
\]
The common literal inventory is preserved under reordering.
\end{proof}

The $C_j$ factors also enjoy the independent assignment of signs to each letter:
\begin{gather*}
	C_j^\varepsilon = x_{j-1}^{\varepsilon_{j-1}}\ldots x_4^{\varepsilon_4} = I+ \sum_{r=4}^{j-1} \varepsilon_r E_{r,r+1}, \\
	\shortintertext{so that}
	\big( (C_j^\varepsilon)^{-1} \big)_{r,j} = (-1)^{j-r} \prod_{s=r}^{j-1} \varepsilon_s = \pm1.
\end{gather*}

In particular, the considerations preceding \cref{lemma:reservoir-surjective} still work, hence the statement of \cref{lemma:reservoir-surjective} holds also for reservoir words with arbitrarily signed selectors and $C_j$ factors. Note also that the signed reservoir words share both the literal and net inventories.

\begin{corollary}\label{cor:signed-reservoir-surjective}
	After arbitrary sign changes inside every selector and for each $C_j$ factor, all reservoir words $R_\utup$ have the same literal and net inventories, and $\utup \mapsto R_\utup R_\ztup^{-1}$ is surjective onto $U_3$.
\end{corollary}

Let us now investigate how well can the net inventory be controlled by these sign changes. Specifically, fix a color $c$ and consider how much can the corresponding net sum changes under one of these sign changes. A selector on $i,i+1,i+2$ with inventory $v$ can contribute $v_{c-i+1}$, while a $C_j$ term can contribute at most $1$ (when $\kappa_c>0$, i.e. $c\geqslant 4$). Thus the maximal net change is
\begin{equation}
	\label{eq:signed-reservoir-changes-max}
	b_c = \max \Bigg( [c\geqslant 4], \max_{\substack{z_{i,v}>0,\\ c-2 \leqslant i \leqslant c,d-2}} v_{c-i+1} \Bigg).
\end{equation}
Note that in case $d=2$ the inner maximum is over an empty set, hence $b_1=b_2=0$.

\begin{lemma}\label{lemma:signed-discrepancy}
	Let $s\in\mathbb{Z}_{\geqslant 0}$. If $s=0$, let $H=b=0$. If $s\geqslant 1$, let $w_1,\ldots,w_s$ be positive integers, let $H=w_1+\ldots+w_s$ and $b=\max_r w_r$. For every $z\in[-H,H]$ there exist signs $\eta_r=\pm 1$ such that
	\[
	\left| z - \sum\nolimits_{r=1}^s \eta_r w_r \right| \leqslant b.
	\]
\end{lemma}
\begin{proof}
For $s=0$, the only possible $z\in[-H,H]$ is $z=0$, and the claim is immediate. Suppose now that $s\geqslant 1$.
	
Take $y=(H-z)/2\in[0,H]$ and consider the partial sums $0,w_1,w_1+w_2,\ldots,H$. The consecutive sums differ by at most $b$, so one of them (say $P=w_1+\ldots+w_i$) is at distance at most $b/2$ from $y$. Set $\eta_1=\ldots=\eta_i=-1$ and $\eta_{i+1}=\ldots=\eta_s=1$. Then the signed total sum is $H-2P$ and $|z-(H-2P)|=2|y-P|\leqslant b$.
\end{proof}
This lemma asserts that one can choose the signs in the reservoir word $R_\utup$ in such a way that the net inventory entries are within $b_c$ from any desired value in $[-H_c,H_c]$.

\subsection{First two superdiagonals}

We now deal with the first two superdiagonals. We shall construct a word that simultaneously
\begin{itemize}
	\item has net inventory in each color $c$ equal to a prescribed integer $a_c$, thus providing the required first superdiagonal;
	\item exhibits a relative ordering of $x_c$ and $x_{c+1}$ that produces prescribed entries on the second superdiagonal.
\end{itemize}
For every color $c$ let $T_c$ be a non-negative integer. Choose signs $\varepsilon_{c,1},\ldots,\varepsilon_{c,T_c} = \pm 1$ and form the ordered sequence $L_c = (x_c^{\varepsilon_{c,1}}, \ldots,x_c^{\varepsilon_{c,T_c}})$. Its net inventory is $\sum \varepsilon_{c,r}$. Such a list with prescribed net inventory $a_c$ exists if and only if $T_c\geqslant |a_c|$ and $T_c\equiv a_c \pmod{2}$ (because the numbers of positive and negative occurrences are $(T_c+a_c)/2$ and $(T_c-a_c)/2$).

An interleaving of $L_c$ and $L_{c+1}$ is a word $W$ containing all their occurrences and preserving the internal order of each list (equivalently, removing all $x_c$ from it recovers $L_{c+1}$, and similarly for $x_{c+1}$ and $L_c$).

Denote by $\Omega_c(W)$ the set of all pairs $(r,s)\in\{1,\ldots,T_c\}\times\{1,\ldots,T_{c+1}\}$ such that the $r$-th occurrence of $L_c$ in $W$ precedes the $s$-th occurrence of $L_{c+1}$. Define then
\[
p_c(W) = \sum_{(r,s)\in\Omega_c(W)} \varepsilon_{c,r} \varepsilon_{c+1,s}.
\]
As discussed in the introduction, $p_c(W)$ is precisely the $(c,c+2)$-entry of the two-color word $W$.

In what follows we only consider one particular choice of ordering on $L_c$. Namely, define
\begin{gather*}
	\eta_c = \begin{cases}
		1, & a_c\geqslant 0, \\
		-1, & a_c < 0,
	\end{cases}
	\qquad
	P_c = \frac{T_c+|a_c|}{2},
	\qquad
	N_c = \frac{T_c-|a_c|}{2}, \\
	\shortintertext{and set}
	L_c = \Big( \underbrace{x_c^{\eta_c},\ldots,x_c^{\eta_c}}_{P_c}, \underbrace{x_c^{-\eta_c},\ldots,x_c^{-\eta_c}}_{N_c} \Big).
\end{gather*}
Its net inventory is $\eta_c(P_c-N_c) = \eta_c|a_c| = a_c$.

\begin{lemma}
	The possible values of $p_c(W)$ over all interleavings contain a consecutive interval whose endpoint difference is
	\[
	\frac{T_c T_{c+1} + |a_c a_{c+1}|}{2}.
	\]
	Consequently, every residue class modulo $m$ is attained if $T_c T_{c+1} + |a_c a_{c+1}| \geqslant 2(m-1)$.
\end{lemma}
\begin{proof}
Changing all signs in one of the two lists changes the sign of $p_c(W)$ and the sign of that list's net sum, so it suffices to prove the lemma in case $a_c, a_{c+1} \geqslant 0$, and we can assume that in both list positive occurrences come before the negative ones.

Compare the following two interleavings (here $c^\pm$ stands for $x_c^{\pm k}$ for some $k$):
\[
W_1 = c^+ (c+1)^+ c^- (c+1)^- \quad \text{and} \quad W_2 = (c+1)^+ c^+ (c+1)^- c^-.
\]
In both words, the pairs of the form $c^+(c+1)^-$ contribute $-P_c N_{c+1}$ to $p_c(W_i)$. In $W_1$, there are also $P_c P_{c+1}$ pairs of the form $c^+(c+1)^+$ and $N_c N_{c+1}$ pairs of the form $c^-(c+1)^-$. Thus
\[
p_c(W_1)-p_c(W_2) = P_c P_{c+1} + N_c N_{c+1} = \frac{T_c T_{c+1} + a_c a_{c+1}}{2}.
\]
Note also that one can transform $W_1$ to $W_2$ by a sequence of swaps of adjacent occurrences of $c$ and $c+1$, and each such swap changes $p_c$ by $\pm 1$, which provides all intermediate values.
\end{proof}

\begin{lemma}\label{lemma:word-reconstruction-from-projections}
	For each $c=1,\ldots,d-1$, choose an interleaving $W_c$ of $L_c$ and
	$L_{c+1}$. Then there exists a word $W$ whose projection onto colors
	$c,c+1$ is $W_c$ for every $c=1,\ldots,d-1$.
\end{lemma}

\begin{proof}
	Start with $L_1$. Suppose that a word $V$ on colors $1,\ldots,c$ has
	been constructed whose single-color projections are $L_1,\ldots,L_c$
	and whose adjacent-pair projections are $W_1,\ldots,W_{c-1}$.
	
	Write $L_c=(\ell_1,\ldots,\ell_t)$, where the $\ell_j$ are the signed
	occurrences of color $c$ in their given order. Split $V$ and $W_c$
	at these occurrences to write
	\[
	V=A_0\ell_1 A_1\cdots\ell_t A_t,
	\qquad
	W_c=B_0\ell_1 B_1\cdots\ell_t B_t.
	\]
	Each $A_j$ contains only colors less than $c$, and $B_0,\ldots,B_t$
	are successive, possibly empty blocks of $L_{c+1}$. Form the word
	\[
	A_0B_0\ell_1 A_1B_1\cdots\ell_t A_tB_t.
	\]
	Deleting color $c+1$ recovers $V$, so all earlier projections are
	preserved. Keeping only colors $c,c+1$ deletes the $A_j$ and recovers
	$W_c$. The projection onto color $c+1$ is $B_0\cdots B_t=L_{c+1}$.
	
	If $L_c$ is empty, there is one gap and the new word is $VB_0$, with
	$B_0=L_{c+1}$. Repeat the construction through color $d$.
\end{proof}


\begin{corollary}\label{cor:signed-superdiagonals-word}
	If $T_c\geqslant |a_c|$, $T_c\equiv a_c \pmod{2}$ and $T_c T_{c+1}+|a_c a_{c+1}| \geqslant 2(m-1)$ for all $c$, then there exists a word with literal inventories $T_c$, net inventories $a_c$ and the prescribed second-superdiagonal entries.
\end{corollary}

\subsection{Diameter theorem}

Denote $\tau = \left\lceil \sqrt{2(m-1)} \right\rceil$. Let $H_c$ and $b_c$ be the quantities calculated for some fixed reservoir word $R_\utup$.

\begin{theorem}\label{thm:u-diameter-general}
	If
	\begin{equation}
		\crefalias{equation}{inequality}
		\label{eq:diameter-budget-general}
		H_c+\max(b_c, \tau+1) \leqslant q
	\end{equation}
	for all $c=1,\ldots,d$, then $\operatorname{diam}U = dq$.
\end{theorem}
\begin{proof}
Fix an element $g\in U$. Conjugating by a suitable diagonal matrix with $\pm1$ on the diagonal allows to make all entries $r_c$ on the first superdiagonal belong to $\{0,1,\ldots,q\}$ while preserving the generating set and thus the distances.

Fix a color $c$. If $r_c\leqslant H_c$, apply \cref{lemma:signed-discrepancy} with $z=r_c$ to choose the signs in $R_\utup$ such that the net inventory $h_c$ satisfies $|r_c-h_c|\leqslant b_c$. If $r_c > H_c$, choose all the signs to be positive. Then $h_c=H_c$ and $0<r_c-h_c \leqslant q-H_c$. The signs can be chosen for all colors independently at the same time. By \cref{cor:signed-reservoir-surjective} the signed reservoir word $R_\utup$ allows to cover $U_3$ with values of $R_\utup R_\ztup^{-1}$.

Denote $a_c = r_c-h_c$ and choose $T_c$ to be the smallest integers such that $T_c\geqslant \max(\tau, |a_c|)$ and $T_c \equiv a_c\pmod{2}$. We claim that $H_c+T_c\leqslant q$.

Consider first the case $|r_c-h_c|\leqslant b_c$. If $|a_c|\geqslant \tau$, then $T_c=|a_c|\leqslant b_c$. If $|a_c|<\tau$, then $T_c\leqslant \tau+1$. Thus either way $T_c\leqslant \max(b_c, \tau+1) \leqslant q-H_c$.

Consider the case $r_c>H_c$. If $a_c \geqslant \tau$, then $T_c=a_c \leqslant q-H_c$, and if $a_c<\tau$, then $T_c\leqslant \tau+1\leqslant q-H_c$.

Since $T_c\geqslant \tau$, one has $T_c T_{c+1} \geqslant \tau^2 \geqslant 2(m-1)$, and \cref{cor:signed-superdiagonals-word} provides a signed word $S$ with literal inventories $T_c$, net inventories $a_c$ and arbitrary prescribed second-superdiagonal entries.

The first-superdiagonal entries of $R_\ztup S$ are $h_c+a_c=r_c$. On the other hand,
\[
(R_\ztup S)_{c,c+2} = S_{c,c+2} + h_c a_{c+1} + (R_\ztup)_{c,c+2}.
\]
The last two summands are fixed, while $S_{c,c+2}$ can take any prescribed value, so one can choose them in such a way that $(R_\ztup S)$ has the same second superdiagonal as $g$.

Since the first two superdiagonal of $g$ and $R_\ztup S$ coincide, they belong to the same coset modulo $U_3$, so $f = g\cdot(R_\ztup S)^{-1} \in U_3$. Choose the parameters tuple $\utup$ such that $R_\utup R_\ztup^{-1} = f$ (possible by \cref{cor:signed-reservoir-surjective}). This gives $R_\utup R_\ztup^{-1} = gS^{-1}R_\ztup^{-1}$, or $R_\utup S=g$. The word length of $R_\utup S$ is $\sum_{c=1}^d (H_c+T_c) \leqslant dq$.
\end{proof}
\begin{corollary}\label{cor:u3-diameter-12}
	If $m\geqslant 12$, then $\operatorname{diam} U(3,\zmz) = 2q$.
\end{corollary}
\begin{proof}
Indeed, in case $d=2$ the assumption of \cref{thm:u-diameter-general} specializes to $\tau+1\leqslant q$. A direct check shows that for $q\geqslant 6$ one has $(q-1)^2\geqslant  2(m-1)$.
\end{proof}

\section{Starting values of $m$}
\label{sec:m-starting}
Assume $d\geqslant 3$. For a specific pair $(n,m)$ the procedure for checking whether the assumption of \cref{thm:u-diameter-general} holds for some choice of the parameters is as follows:
\begin{enumerate}
	\item Enumerate elements of $\mathcal{P}_3(m-1)$;
	\item Search over non-negative integers $z_{i,v}$ satisfying \cref{eq:selector-occurrence-numbers};
	\item Calculate $H_c$ and $b_c$ as given by \cref{eq:reservoir-literal-inventory,eq:signed-reservoir-changes-max};
	\item Verify the inequalities (\ref{eq:diameter-budget-general}) in the assumption for all colors.
\end{enumerate}
This is an integer feasibility problem that can be reformulated as a mixed integer linear programming problem.

Thus to find some small values $m_d$ such that the diameter formula holds for all $m\geqslant m_d$ it suffices to run the above feasibility check starting from some $M_d$ where it definitely holds down until an unfeasible one is met. We shall now find an analytic formula for one such choice of $M_d$.

\subsection{Analytic formula for $m$}
Define $h_2(C) = \lceil \sqrt{C} \rceil$ for $C\geqslant 0$.
For every $C\geqslant 0$ there is a pair $(a,b)\in\mathcal{B}(C)$ with $a,b\leqslant h_2(C)$. For $C=0$, take $(0,0)$. For $C>0$, minimize $a+b$ over positive pairs with $ab\geqslant C$ and $a,b\leqslant h_2(C)$. The pair $(h_2(C),h_2(C))$ belongs to this finite set, while any strictly smaller admissible pair does as well and has a smaller sum, so the minimizing pair belongs to $\mathcal{B}(C)$.
Define now
\begin{equation}
	\label{eq:height-analytic-bound}
	h_3(M) = \min_{s=1,\ldots,M} \max\Big( 2h_2(s-1) + 2h_2\big( \lfloor M/s \rfloor \big), s+[s>1] \Big).
\end{equation}

For a fixed $s$, take $Q=\lfloor M/s\rfloor$. Choose
$(a,b)\in\mathcal{B}(Q)$ with $a,b\leqslant h_2(Q)$ and
$(p,r)\in\mathcal{B}(s-1)$ with $p,r\leqslant h_2(s-1)$.
The right/right choice in \cref{result:selector-3-compound},
with the second lift omitted when $s=1$, gives
\begin{align*}
	v_\mathrm{RR} &= \big(2(a+p),2(b+r),s+[s>1]\big) \\
	&\leqslant \big(2h_2(Q)+2h_2(s-1),2h_2(Q)+2h_2(s-1),s+[s>1]\big),
\end{align*}
where the inequality is coordinatewise.
Choose $s$ attaining the minimum in \cref{eq:height-analytic-bound}.
Among the candidates coordinatewise bounded by $v_\mathrm{RR}$,
choose one with smallest coordinate sum. It belongs to
$\mathcal{P}_3(M)$, since any strictly smaller candidate would
also satisfy the bound. Each of its entries is at most $h_3(M)$.
If every selector used in the reservoir has inventory entries
at most $h$, then \cref{eq:reservoir-literal-inventory} gives

%
\[
H_c \leqslant \kappa_c + h S_c,
\]
where $S_c$ is the total number of occurrences of selectors that use color $c$. The same argument that leads to \cref{eq:selector-occurrence-numbers,eq:selector_color_contribution} shows that
\[
S_c = \sum_{i=\max(1,c-2)}^{\min(c,d-2)} \rho_i = \sum_{i=\max(1,c-2)}^{\min(c,d-2)} (d-i-1).
\]
For $c=1,2,3$ one has $\kappa_c=0$, and so for $d\geqslant 4$
\[
S_1=\rho_1=d-2, \qquad S_2=\rho_1+\rho_2=2d-5, \qquad S_3=\rho_1+\rho_2+\rho_3=3d-9.
\]
For $c\geqslant 4$ one has $\kappa_c = d+1-c$, with largest value $\kappa_4=d-3$. For $d\geqslant 5$ one has $S_4=\rho_2+\rho_3+\rho_4 = 3d-12$, while as $c\geqslant 4$ increases, both $S_c$ and $\kappa_c$ decrease, so $H_c\leqslant (d-3)+(3d-12)h$. In case $d=4$ there is only one such color used, $c=4$, and the first bound holds, because $S_4=\rho_2=1$ and $\kappa_4=1$, so $H_4\leqslant h+1\leqslant(3d-9)h$. Here we treat $\rho_i$ as zero for a triple that falls beyond the last possible starting color.

Combining the inequalities for all colors, one gets that for $d\geqslant 4$
\[
H_c \leqslant \max\big( (3d-9)h, (3d-12)h+d-3 \big).
\]
For $d=3$ there is just one selector, while $\kappa_c=0$, so $H_c\leqslant h$.

Note also that $b_c\leqslant h$ by definition, \cref{eq:signed-reservoir-changes-max}. This leads to the following specialization of \cref{thm:u-diameter-general}.

Denote $h=h_3(m-1)$ and
\begin{equation}
	\label{eq:height-analytic-specialized}
	K_d(h) = \begin{cases}
		h, & d=3, \\
		\max\big( (3d-9)h, (3d-12)h+d-3 \big), & d\geqslant 4.
	\end{cases}
\end{equation}

\begin{corollary}
	\label{cor:diameter-bound-analytic-general}
	Let $d\geqslant 3$. If $\left\lfloor \dfrac{m}{2} \right\rfloor - K_d(h) \geqslant \max\bigg( h, \left\lceil \sqrt{2(m-1)} \right\rceil + 1 \bigg)$, then $\operatorname{diam} U = dq$.
\end{corollary}

We are now going to show that the assumption of this proposition hold for $m\geqslant 48 d^{3/2}$.

Put
\[
\lambda = 2^{2/3}, \qquad \mu = \frac{4}{3}2^{1/3}, \qquad F(M) = \lambda M^{1/3} + \mu M^{1/6} + 6.
\]
\begin{lemma}\label{lemma:h-F-ineq}
	For every integer $M\geqslant 8$ the inequality $h_3(M) \leqslant F(M)$ holds.
\end{lemma}
\begin{proof}
Denote $t=M^{1/6}$, so $t\geqslant\sqrt{2}$, and set $u=\lambda t^2 + \mu t$, $s=\lceil u \rceil$, so $F(M)=u+6$. Note that since $\lambda,\mu<2$, one has $u<2t^2+2t \leqslant 4t^2 \leqslant t^6 = M$. Therefore $1\leqslant s\leqslant M$.

We shall use the following two elementary inequalities. For $a>0$ and $b\geqslant 0$
\begingroup
\crefalias{equation}{inequality}
\begin{gather}
	\label{ineq:elementary-sqrt-ab}
	2\sqrt{a+b} \leqslant 2\sqrt{a}+\frac{b}{\sqrt{a}}, \\
	\shortintertext{and for $v\geqslant 0$}
	\label{ineq:elementary-1v-12}
	(1+v)^{-1/2} \leqslant 1-\frac{v}{2}+\frac{3v^2}{8}.
\end{gather}
\endgroup
Apply \cref{ineq:elementary-sqrt-ab} to $a=\lambda t^2$ and $b=\mu t$:
\[
2\sqrt{u} \leqslant 2\sqrt{\lambda} t + \frac{\mu}{\sqrt{\lambda}} = 2\sqrt{\lambda} t + \frac{4}{3}.
\]
Now rewrite $u=\lambda t^2+\mu t = \lambda t^2\big( 1 + \frac{\mu}{\lambda t} \big) = \lambda t^2 (1+v)$, where $v=\frac{\mu}{\lambda t}$. Note also that $\frac{2}{\sqrt{\lambda}}=\lambda$, then by \cref{ineq:elementary-1v-12}
\[
	\frac{2t^3}{\sqrt{u}} = \lambda t^2 (1+v)^{-1/2} 
	\leqslant \lambda t^2 \big( 1-\frac{v}{2}+\frac{3v^2}{8} \big)
	= \lambda t^2 -\frac{\mu t}{2} + \frac{3\mu^2}{8\lambda}
	= \lambda t^2 - \frac{\mu}{2} t + \frac{2}{3}.
\]
Adding these two inequalities and using the fact that $2\sqrt{\lambda}-\mu/2=\mu$, one gets
\[
2\sqrt{u} + \frac{2t^3}{\sqrt{u}} \leqslant u+2.
\]
Consider now the terms in the definition of $h_3$ (\cref{eq:height-analytic-bound}). The first is
\[
	2\left\lceil \sqrt{s-1}\right\rceil + 2\left\lceil\sqrt{\lfloor M/s \rfloor)}\right\rceil
	\leqslant 2\sqrt{s-1} + 2 + 2\sqrt{\lfloor M/s \rfloor)} + 2
	< 2\sqrt{u} + \frac{2t^3}{\sqrt{u}} + 4 \leqslant u+6 = F(M).
\]
Here we used $s-1 < u \leqslant s$, $\lceil \sqrt{z} \rceil \leqslant \sqrt{z}+1$ and $\sqrt{\lfloor M/\lceil u\rceil\rfloor} \leqslant \sqrt{M/u}$. The second term is
\[
	s+[s>1] < u+2 < F(M),
\]
hence $h_3(M) \leqslant F(M)$.
\end{proof}

Denote $P(M) = \sqrt{2M}+2$. Then $\left\lceil \sqrt{2M} \right\rceil + 1 \leqslant P(M)$.
\begin{lemma}
	Fix $d\geqslant 3$. If an integer $m_0\geqslant 9$ satisfies
	\begin{equation}
		\crefalias{equation}{inequality}
		\label{ineq:m0-K}
		\frac{m_0}{2}-1 \geqslant K_d\big( F(m_0-1) \big) + \max\big( F(m_0-1), P(m_0-1) \big),
	\end{equation}
	then the assumption of \cref{cor:diameter-bound-analytic-general} hold for all $m\geqslant m_0$.
\end{lemma}
\begin{proof}
Denote $A(m) = K_d\big( F(m-1) \big) + \max\big( F(m-1), P(m-1) \big)$. From the definitions of $K_d$ (\cref{eq:height-analytic-specialized}) we see that for $d\geqslant 4$ one can rewrite, expanding each of the maxima and combining the options,
\[
A_m = \max \begin{pmatrix}
	(3d-8)F(m-1), \\
	(3d-9)F(m-1)+P(m-1), \\
	(3d-11)F(m-1)+d-3, \\
	(3d-12)F(m-1)+d-3+P(m-1)
\end{pmatrix}.
\]
For $d=3$, there are only two options, so $A(m) = \max\big( 2F(m-1), F(m-1)+P(m-1) \big)$.

Both $F(M)$ and $P(M)$ are non-negative linear combinations of $M^{1/6}$, $M^{1/3}$, $M^{1/2}$ and $1$. Since $\frac{(m-1)^a}{m}$ is non-increasing for $m\geqslant 2$ and $0\leqslant a\leqslant \frac{1}{2}$, the ratio $\frac{A(m)}{m}$ is also non-increasing.

At the same time, $\frac{m/2-1}{m} = \frac{1}{2}-\frac{1}{m}$ is increasing, so if $\frac{A(m_0)}{m_0} \leqslant \frac{1}{2}-\frac{1}{m_0}$, then for every $m\geqslant m_0$
\[
\frac{A(m)}{m} \leqslant \frac{A(m_0)}{m_0} \leqslant \frac{1}{2}-\frac{1}{m_0} \leqslant \frac{1}{2}-\frac{1}{m},
\qquad \text{hence} \qquad
A(m) \leqslant \frac{m}{2}-1 \leqslant \left\lfloor \frac{m}{2} \right\rfloor.
\]
Now since $K_d(t)$ is non-decreasing with $t$, and $F(m-1) \geqslant h_3(m-1)$ (by \cref{lemma:h-F-ineq}, because $m-1\geqslant 8$),
\[
	\left\lfloor \frac{m}{2} \right\rfloor \geqslant K_d\big(F(m-1)\big) + \max\big( F(m-1), P(m-1) \big)
	\geqslant K_d(h) + \max\big( h, \left\lceil \sqrt{2(m-1)} \right\rceil + 1 \big). \qedhere
\]
\end{proof}
\begin{lemma}
	\label{lemma:m_bound_analytic}
	Let $d\geqslant 3$. If $m\geqslant m_0=\left\lceil 48 d^{3/2} \right\rceil$, then \cref{ineq:m0-K} holds and therefore $\operatorname{diam} U = dq$.
\end{lemma}
\begin{proof}
Denote $M_0 = m_0-1$.

If $d=3$, then $M_0 = 249$, and one can directly verify that $F(M_0) < P(M_0)$, and since in this case $K_d(t)=t$, also $\frac{m_0}{2}-1 > F(M_0) + P(M_0)$, hence the required inequality.
	
Assume now that $d\geqslant 4$.	Note that $M_0<48d^{3/2}$ and $\frac{m_0}{2}-1 \geqslant 24d^{3/2}-1$. Put $x=d^{1/4}$, then
\begin{align*}
	F(M_0) & = \lambda M_0^{1/3} + \mu M_0^{1/6} + 6 \\
	& < 2^{2/3}\cdot \big(48d^{3/2}\big)^{1/3} + \frac{4}{3} 2^{1/3}\cdot\big(48d^{3/2}\big)^{1/6} + 6 \\
	& = 4\cdot 3^{1/3}\cdot d^{1/2} + 8\cdot 3^{-5/6} \cdot d^{1/4} + 6 \\
	& = 4\cdot 3^{1/3}\cdot x^2 + 8\cdot 3^{-5/6} \cdot x + 6 = f(x).
\end{align*}
On the other hand, $P(M_0) = \sqrt{2M_0}+2 < 4\sqrt{6}\cdot x^3 + 2 = p(x)$.

Thus $\max(F(M_0),P(M_0)) < f(x) + p(x)$, and \cref{ineq:m0-K} follows from
\[
	24x^6-1 \geqslant K_d(f(x)) + f(x) + p(x).
\]
Depending on the value of $K_d(f(x))$, this translates into one of
\begin{align}
	24x^6-1 & > (3x^4-9)f(x) + f(x) + p(x), \\
	24x^6-1 & > (3x^4-12)f(x) + x^4-3 + f(x) + p(x),
\end{align}
which can be checked to hold for all values of $x$ by a CAS\footnote{\url{https://github.com/special-linear/unitriangular_modular/blob/main/calculations/m_bounds_48d32.ipynb}}.
\end{proof}

\begin{remark}
	It can be shown that the best estimate on the starting value $m_d$ obtained by the procedure described at the beginning of \cref{sec:m-starting} is $12\sqrt{6}d^{3/2}+12\sqrt[4]{24}d^{5/4}+O(d) \approx 29.39d^{3/2}+26.56d^{5/4}+O(d)$.
\end{remark}

\subsection{Lower bounds on $m$}
\label{sec:m-lower-bounds}
We shall now show that the value $m_0(d)$ such that $\operatorname{diam} U(d+1,\zmz) = dq$ holds for all $m\geqslant m_0(d)$ must indeed grow with $d$.

Consider all possible unsigned words in the alphabet $\{1,\ldots,d\}$. We will freely exchange the adjacent letters $i$ and $i+1$ whenever $|i-j|>2$, because the corresponding generators $x_i$ and $x_{i+1}$ commute. We call the corresponding equivalence classes of words the commutation classes.

For a word $w$, let $\psi_i(w)$ be its projection on the binary alphabet $\{i, i+1\}$.
\begin{lemma}\label{lemma:commutation-classes-bijection}
	Among words containing $t_i$ copies of $x_i$, the map
	\[
		[w] \mapsto \big( \psi_1(w), \ldots, \psi_{d-1}(w) \big)
	\]
	is a bijection from commutation classes to the Cartesian product of sets of possible adjacent binary projections. Therefore the exact number of commutation classes is
	\[
		\mathcal{T}(t_1,\ldots,t_d) = \prod_{i=1}^{d-1} \binom{t_i+t_{i+1}}{t_i}.
	\]
\end{lemma}
\begin{proof}
Suppose two words $w,w'$ have the same adjacent projections, and let $a$ be the first letter of $w$. Any letter before the first $a$ in $w'$ is neither $a-1$ nor $a+1$ (otherwise $\psi_a(w)\neq\psi_a(w')$). Therefore $a$ commutes with all letters before it in $w'$, so it can be mowed to the first position. One can remove the common initial $a$ from both words and induct on length. This proves injectivity.

Surjectivity is proven in the same way as \cref{lemma:word-reconstruction-from-projections}.
\end{proof}

Let $m=2q+1$ and consider $\mathcal{F}_q = \pi^{-1}(q,\ldots,q)$, where $\pi\colon U(n,\zmz) \to (\zmz)^d$ is the abelianization map. There are $D=\binom{d}{2}$ entries above the first superdiagonal, so $|\mathcal{F}_q| = m^D$. Suppose that a word of length at most $dq$ represents an element of this fibre. If $p_i$ and $n_i$ are the positive and negative counts of $x_i$ in this word, then $p_i-n_i \equiv q \pmod{2q+1}$ and $p_i+n_i \geqslant q$. The total length bound forces $p_i+n_i = q$ for every $i$. Since $|p_i-n_i|\leqslant q$ and the only integer in $[-q,q]$ congruent to $q$ modulo $2q+1$ is $q$, one has $p_i=q$, $n_i=0$. Thus every element of $\mathcal{F}_q$ lying in the ball or radius $dq$ must be the value of a positive word with exactly $q$ copies of each generator. \Cref{lemma:commutation-classes-bijection} bounds the number of such values by $\binom{2q}{q}^{d-1}$. Thus covering all $m^D$ elements requires
\[
	\binom{2q}{q}^{d-1} \geqslant m^D.
\]
If $m=2q$ and $d\geqslant 3$, choose some $c\in\{2,\ldots,d-1\}$. Consider the fibre with simple coordinates $q$, except for coordinate $c$, which is $q-1$. A representing word needs at least $q$ letters of every color other than $c$, and at least $q-1$ letters of color $c$. The minimum total is $dq-1$. Every literal count has the same parity as its net count, so any increase above this minimum is even. Therefore a word of length at most $dq$ must have exactly these minimum counts.

The $q-1$ letters of color $c$ are all positive. In every other, the $q$ letters are either all positive or all negative. In total there are $2^{d-1}$ sign patterns.

Denote $B_q = \binom{2q}{q}$. For one fixed sign patters, every adjacent projection not incident with $c$ has $B_q$ choices, while each incident projection has $\binom{2q-1}{q-1} = \frac{1}{2}B_q$ choices. The bound given by \cref{lemma:commutation-classes-bijection} is thus $B_q^{d-3} (\frac{1}{2}B_q)^2 = \frac{1}{4} B_q^{d-1}$. The union over sign patterns has at most $2^{d-1}\cdot \frac{1}{4} B_q^{d-1} = 2^{d-3} B_q^{d-1}$ values. Thus the diameter $dq$ required
\[
	2^{d-3} \binom{2q}{q}^{d-1} \geqslant m^D.
\]
Since $\binom{2q}{q} \leqslant 4^q$, the odd modulus $m=2q+1$ must satisfy $4^{q(d-1)} \geqslant \binom{2q}{q}^{d-1} \geqslant m^{d(d-1)/2}$, or, after taking base-$2$ logarithms and canceling $d-1$, 
\[
	q\geqslant \frac{d}{4} \log_2(2q+1).
\]
From this one immediately sees that the smallest value $m_0(d)$ such that $\operatorname{diam} U(d+1,\zmz) = dq$ holds for all $m\geqslant m_0(d)$ must grow faster than linear with $d$. In fact, it is not hard to show that
\[
	m_0(d) \geqslant \frac{d}{2}\big(\log_2 d + \log_2\log_2 d-1+o(1)\big).
\]

\subsection{Summary of bounds and diameter values}
\begin{figure}[h]
\centering
\includegraphics[width=\linewidth]{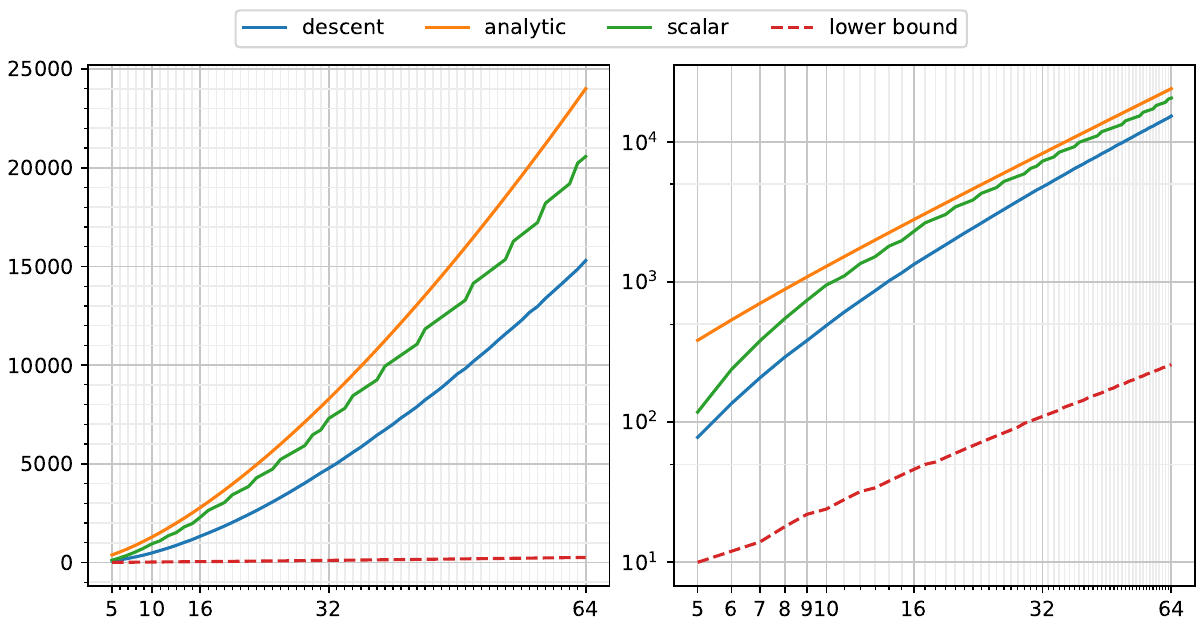}
\caption{\label{fig:m-bounds}The upper and lower bounds on the starting values of $m$ in linear and doubly logarithmic scales. The upper bounds (in solid) are the same as in \cref{table:m_bounds}, and the lower bound (in dashed) is the one from \cref{sec:m-lower-bounds}.}
\end{figure}

The exact diameters of some of the groups under consideration are listed in \cref{table:diameters-bfs}. The starting values of $m$ as provided by the bounds in \cref{sec:m-lower-bounds} are collected in \cref{table:m_bounds}. \cref{fig:m-bounds} displays the same data.
\begin{table}[h]
\centering
\begin{tabular}{l@{\quad}rrrrrrrrrrrrrrrrrrr}
	\toprule
	& \multicolumn{19}{c}{$m$} \\
	\cmidrule(lr){2-20}
	$n$ & $2$ & $3$ & $4$ & $5$ & $6$ & $7$ & $8$ & $9$ & $10$ & $11$ & $12$ & $13$ & $14$ & $15$ & $16$ & $17$ & $18$ & $19$ & $20$ \\
	\midrule
	$3$ & $4$ & $4$ & $6$ & $6$ & $8$ & $8$ & $8$ & $8$ & $10$ & $10$ & $12$ & $12$ & $14$ & $14$ & $16$ & $16$ & $18$ & $18$ & $20$ \\
	$4$ & $8$ & $8$ & $10$ & $10$ & $13$ & $12$ & $14$ & $13$ & $16$ & $15$ & $18$ & $18$ & $21$ & $21$ & $24$ & $24$ & $27$ & $27$ & $30$ \\
	$5$ & $12$ & $12$ & $16$ & $16$ & $20$ & $19$ & $20$ & $20$ & $24$ & $23$ & $26$ & $25$ & $28$ & $28$ & $32$ & $32^\daggersup$ & $36^\daggersup$ & $36^\daggersup$ & $40^\daggersup$ \\
	$6$ & $19$ & $18$ & $22$ & $22$ & $26$ & $25^\daggersup$ & $28^\daggersup$ & $27^\daggersup$ & $32^\daggersup$ & $30^\daggersup$ &  $34^\daggersup$ &  &  &  &  &  &  &  &  \\
	$7$ & $26$ & $24$ &  $30^\daggersup$ & $30^\daggersup$ & $34^\daggersup$ & $34^\daggersup$ &  &  &  &  &  &  &  &  &  &  &  &  &  \\
	$8$ & $34$ & $32^\daggersup$ & $38^\daggersup$ & $38^\daggersup$ &  &  &  &  &  &  &  &  &  &  &  &  &  &  &  \\
	$9$ & $43^\daggersup$ & $40^\daggersup$ &&&&&&&&&&&&&&&&& \\
	$10$ & $53^\daggersup$ &&&&&&&&&&&&&&&&&& \\
	$11$ & $64^\daggersup$ &&&&&&&&&&&&&&&&&& \\
	\bottomrule
\end{tabular}
\caption{\label{table:diameters-bfs}Diameters of $U(n,\zmz)$. The values marked with $^\dagger$ are obtained by agentic reasoning with certificates formalized in Lean, and the rest are obtained by a breadth-first search.}
\end{table}

\begin{table}[h]
\centering
\begin{tabular}{@{}rrrr@{\quad\qquad}rrrr@{\quad\qquad}rrrr@{}}
	\toprule
	n & \rightslantedlabel{descent}	& \rightslantedlabel{scalar} & \rightslantedlabel{analytic} &
	n & \rightslantedlabel{descent}	& \rightslantedlabel{scalar} & \rightslantedlabel{analytic} &
	n & \rightslantedlabel{descent}	& \rightslantedlabel{scalar} & \rightslantedlabel{analytic} \\
	\midrule
	5 & 78 & 118 & 384 & 25 & 3072 & 4734 & 5644 & 45 & 8536 & 12122 & 14010 \\
	6 & 136 & 238 & 537 & 26 & 3300 & 5224 & 6000 & 46 & 8844 & 12414 & 14490 \\
	7 & 208 & 382 & 706 & 27 & 3534 & 5456 & 6364 & 47 & 9188 & 12706 & 14976 \\
	8 & 292 & 550 & 889 & 28 & 3778 & 5688 & 6735 & 48 & 9548 & 12998 & 15467 \\
	9 & 382 & 740 & 1087 & 29 & 4020 & 5920 & 7112 & 49 & 9824 & 13290 & 15963 \\
	10 & 490 & 954 & 1296 & 30 & 4278 & 6470 & 7497 & 50 & 10184 & 14140 & 16464 \\
	11 & 610 & 1104 & 1518 & 31 & 4536 & 6714 & 7888 & 51 & 10518 & 14442 & 16971 \\
	12 & 734 & 1356 & 1752 & 32 & 4776 & 7300 & 8285 & 52 & 10852 & 14746 & 17483 \\
	13 & 868 & 1518 & 1996 & 33 & 5024 & 7556 & 8689 & 53 & 11224 & 15050 & 17999 \\
	14 & 1020 & 1804 & 2250 & 34 & 5304 & 7812 & 9100 & 54 & 11576 & 15354 & 18521 \\
	15 & 1164 & 1976 & 2515 & 35 & 5580 & 8446 & 9517 & 55 & 11918 & 16276 & 19048 \\
	16 & 1336 & 2298 & 2789 & 36 & 5846 & 8716 & 9940 & 56 & 12268 & 16592 & 19579 \\
	17 & 1498 & 2644 & 3072 & 37 & 6144 & 8984 & 10368 & 57 & 12668 & 16906 & 20116 \\
	18 & 1668 & 2842 & 3365 & 38 & 6450 & 9252 & 10803 & 58 & 12968 & 17222 & 20657 \\
	19 & 1846 & 3038 & 3666 & 39 & 6720 & 9946 & 11244 & 59 & 13382 & 18204 & 21203 \\
	20 & 2034 & 3432 & 3976 & 40 & 7004 & 10224 & 11691 & 60 & 13748 & 18532 & 21754 \\
	21 & 2232 & 3642 & 4294 & 41 & 7324 & 10504 & 12144 & 61 & 14112 & 18860 & 22309 \\
	22 & 2428 & 3850 & 4620 & 42 & 7604 & 10784 & 12602 & 62 & 14490 & 19186 & 22869 \\
	23 & 2634 & 4292 & 4954 & 43 & 7898 & 11064 & 13066 & 63 & 14860 & 20230 & 23434 \\
	24 & 2852 & 4512 & 5295 & 44 & 8238 & 11830 & 13535 & 64 & 15296 & 20568 & 24003 \\
	\bottomrule
\end{tabular}
\caption{\label{table:m_bounds}Bounds on the starting values of $m$. ``Analytic'' is $\lceil 48 (n-1)^{3/2}\rceil$ as provided by \cref{lemma:m_bound_analytic}, ``scalar'' is given by \cref{cor:diameter-bound-analytic-general}, and ``descent'' denotes the full optimization described at the beginning of \cref{sec:m-starting}.}
\end{table}

\section{Asymptotics for fixed moduli}
\label{sec:fixed-m-asymptotics}
It follows directly from the results of \cite{EllenbergSharpDiameterBound} that, for fixed modulus $m$, the diameters $D(n, m) = \operatorname{diam} U(n,\zmz)$ grow as $\Theta(n^2)$. Denote
\begin{equation}
	\crefalias{equation}{equations}
	\label{eq:diam-leading-coeff-def}
	c_m = \liminf_{n\to\infty} \frac{D(n, m)}{n^2}, \qquad C_m = \limsup_{n\to\infty} \frac{D(n,  m)}{n^2}.
\end{equation}
It also immediately follows that $c_m,C_m = \Theta(\log m)$. We shall now investigate the bounds and asymptotic behavior of $c_m$ and $C_m$.

\begin{proposition} \label{prop:diam-half-n-squared-bound}
	$D(n,m) \geqslant \big\lfloor \frac{n^2}{2} \big\rfloor = \binom{n}{2} + \big\lfloor \frac{n}{2} \big\rfloor$ for $n\geqslant 3$ and $m\geqslant 2$.
\end{proposition}
\begin{proof}
Denote $h=\lfloor (n-1)/2\rfloor$ and $A = I+\sum_{j=1}^h E_{j,n+1-j}$. We will now show that the length of $A$ is at least $\lfloor n^2/2\rfloor$. Reduce modulo any prime divisor $p$ of $m$. For a vector subspace $V\leqslant\mathbb{F}_p^n$, let $S(V) = \{ \max\operatorname{supp}(v) \mid v\in V\setminus\{0\} \}$ (set of all last non-zero coordinates of non-zero vectors). Note that $|S(V)|=\dim V$. Given a matrix, let $V_i$ be the the span of its first $i$ rows. Since $\varnothing = S(V_0) \subset S(V_1) \subset \ldots \subset S(V_n) = \{1,\ldots,n\}$, one can define a permutation $\pi$ by setting $\{\pi(i)\} = S(V_i)\setminus S(V_{i-1})$. An elementary row operation $R_i \leftarrow R_i \pm R_{i+1}$ changes only $V_i$. Consequently, it either leaves $\pi$ unchanged or interchanges two adjacent entries. The permutation corresponding to $I$ is the identity, and for $A_n$ it is the full reversal with two middle entries in increasing order if $n$ is even. If it was the full reversal, the standard bubble sort argument would provide a bound, but in this setting one has to account for some compulsory inefficient operations.

First note that at least $h$ operations must leave the permutation unchanged. To see this, consider, for each $i\leqslant h$, the first use of either index $i$ or $n-i$ (both must eventually occur since $A_{1,n}\neq 0$). Until this moment, the operations were internal to three row blocks of sizes $i, n-2i, i$. Their respective spans are therefore still
\[
	U = \langle e_j+e_{n+1-j} \colon j=1,\ldots,i \rangle, \quad
	V = \langle e_{i+1}, \ldots,e_{n-i} \rangle, \quad
	W = \langle e_{n-i+1},\ldots, e_n\rangle.
\]
Adding a vector from $V$ to a basis vector of $U$ cannot change $S(U)$, since the last non-zero coordinates of $U$ lie strictly to the right of $V$. Similarly, adding a vector of $W$ to a basis vector of $V$ cannot change $S(U+V)$, since modulo $U$ every vector of $W$ is supported on the first $i$ coordinates. Thus the first operation in each of the $h$ disjoint pairs leaves $\pi$ unchanged.

Secondly, if $n=2k$, at least one operation increases the inversion number. Indeed, before the first use of index $k$, row $k$ is still $e_k$, and the preceding rows have independent restrictions to the last $k-1$ coordinates. Adding row $k+1$ therefore replaces $k$ by $k+1$ in $S(V_k)$, so that the middle pair $(k,k+1)$ is exchanged, creating an inversion.

Writing $\delta = [\text{$n$ even}]$, we conclude that the number of operations is at least $\binom{n}{2}-\delta + h + 2\delta = \big\lfloor \frac{n^2}{2} \big\rfloor$.
\end{proof}

\begin{proposition}
	If $m$ has a prime divisor $p\geqslant 5$, then $D(n,m)\geqslant \big\lfloor \frac{n^2}{2} \big\rfloor + \big\lfloor\frac{n-1}{2} \big\rfloor = \binom{n}{2} + n-1$.
\end{proposition}
\begin{proof}
We can assume $n\geqslant 3$, because for $n=2$ the conclusion follows from \cref{remark:abelianization-bound}.
	
Work modulo $p$ and choose $\lambda\in\mathbb{F}_p^*\setminus\{1,-1\}$. Consider $A_n(\lambda) = I + \lambda\sum_{j=1}^h E_{j,n+1-j}$. The argument of \cref{prop:diam-half-n-squared-bound} applies with some changes to account for the coefficients. Namely, for the same $\pi(i) = \min_{v\in R_i+V_{i-1}} \max \operatorname{supp}(v)$, choose any vector $v$ attaining this minimum and set
\[
	a_{\pi(i)} = v_{\pi(i)} \pmod{\{\pm 1\}} \in \mathbb{F}_p^*/\{\pm 1\}.
\]
This is well-defined, since otherwise the difference of two minimizing representatives would be a vector of $V_{i-1}$ with last nonzero coordinate $\pi(i)$, a contradiction.

Suppose that an operation $R'_i=R_i+\varepsilon R_{i+1}$, $\varepsilon=\pm1$, interchanges $\pi(i)$ and $\pi(i+1)$. Then
\[
	R'_i \equiv \varepsilon R_{i+1} \pmod{V_i}, \qquad
	R_i \equiv - \varepsilon R_{i+1} \pmod{V'_i}.
\]
Thus a minimizing representative for the new $i$-th row serves, up to sign, as a minimizing representative for the old $(i+1)$-st row, and a minimizing representative for the old $i$-th row serves similarly for the new $(i+1)$-st row. Hence all coefficients $a_j$ are preserved. Thus all coefficients $a_j$ are preserved.

The $h$ compulsory operations from \cref{prop:diam-half-n-squared-bound} preserve the coefficients as well. Indeed, in both cases considered there, the added row, modulo the span of the preceding rows, is supported strictly to the left of the last nonzero coordinate of the row being modified. Hence neither of the two relevant coefficients changes.

For $1\leqslant j\leqslant h$, the minimizing representatives corresponding to rows $j$ and $n+1-j$ of $A_n(\lambda)$ are
\[
	R_j=e_j+\lambda e_{n+1-j}, \qquad
	R_{n+1-j}-\lambda^{-1}R_j=-\lambda^{-1}e_j,
\]
respectively. Hence $a_{n+1-j}=[\lambda]$ and $a_j=[-\lambda^{-1}]$. Since $\lambda\ne\pm1$, exactly $2h$ coefficients are initially nontrivial, whereas all coefficients of the identity matrix are trivial.

Since each operation changes at most two coefficients,
at least $h$ further operations leaving $\pi$ unchanged
are necessary, giving $D(n,m) \geqslant \big\lfloor \frac{n^2}{2} \big\rfloor+h = \binom{n}{2}+n-1$.
\end{proof}

The following argument is a modification of the construction of Ellenberg and Tymoczko
\cite[Definition~1, Proposition~5 and the proof of Lemma~3]{EllenbergTymoczkoSharpDiameterBound}.
\begin{proposition}
	Denote $k=\lfloor \log_2 m \rfloor$. For all $n,m\geqslant 2$
	\[
		D(n,m) \leqslant k(n-1)(n-2)+2^k(n-1).
	\]
	In particular, $C_m \leqslant \lfloor \log_2 m \rfloor$.
\end{proposition}
\begin{proof}
Consider the first row $(1,a_2,\ldots,a_n)$ of an arbitrary matrix in $U$ as consisting of integers such that $|a_i|\leqslant q$. In at most $n-1$ operations all $a_i$ can be made odd: proceeding from left to right, whenever $a_{i+1}$ is even, add or subtract $a_i$ (already odd), choosing the sign which minimizes the absolute value. Since $q<2^k$, the resulting entries admit a signed binary expansion $a_i = \sum_{j=0}^{k-1} \varepsilon_{ij} 2^j$, $\varepsilon_{ij} = \pm 1$.

For signs $\varepsilon_2,\ldots,\varepsilon_n$, denote $Q = x_2(\varepsilon_2\varepsilon_3)\ldots x_{n-1}(\varepsilon_{n-1}\varepsilon_n)$. Then $Q^{-1} x_1(a\varepsilon_2) Q = I + a \sum_{i=2}^n \varepsilon_i E_{1,i}$. Consider now
\[
	Q_j = \prod_{i=2}^{n-1} x_i(\varepsilon_{ij} \varepsilon_{i+1,j}), \qquad
	W = \prod_{j=0}^{k-1} Q_j^{-1} x_1(2^j \varepsilon_{2j}) Q_j.
\]
The initial factor $Q_0^{-1}$ can be omitted, because multiplication by $Q_0$ preserves the first row. Multiplication by $W^{-1}$ on the right clears the first row, requiring the total of
\[
	(n-1) + (2k-1)(n-2) + \sum_{j=0}^{k-1} 2^j = 2k(n-2) + 2^k
\]
operations. This reduces the problem to a matrix in $U(n-1,\zmz)$, and the resulting recurrence $D(n,m)\leqslant D(n-1,m) + 2k(n-2)+2^k$ implies the claimed bound.
\end{proof}

Among all shortest words representing a given element, consider those having lexicographically least sequences of generator indices sequence, and call such words \emph{admissible}. Every subword of an admissible word is admissible.

Let $\mathcal{W}_i$ be the set of non-empty admissible words beginning with $x_i^{\pm1}$ and involving only generators of indices at most $i$

%

\begin{lemma} \label{lemma:diams-lower-bound-parametric}
	Let $0<t<1$ and $R>0$ be such that $\sum_{w\in\mathcal{W}_i} t^{|w|} \leqslant R$ for every $i$. Then
	\[
		D(n,m) \geqslant \frac{\binom{n}{2}\log m - (n-1)\log(1+R)}{\log(1/t)}.
	\]
\end{lemma}
\begin{proof}
Splitting an admissible word immediately before each occurrence of a new largest index gives a factorization $w=w_1,\ldots w_{n-1}$, where $w_i\in \mathcal{W}_i \cup \{1\}$. Consequently,
\[
	m^{\binom{n}{2}} t^{D(n,m)} \leqslant \sum_{\mathclap{\text{$w$ admissible}}} t^{|w|} \leqslant \prod_{i=1}^{n-1} \Big( 1 + \sum_{w\in\mathcal{W}_i} t^{|w|} \Big) \leqslant (1+R)^{n-1}.
\]
Taking logarithms proves the assertion.
\end{proof}

Give each word $w$ weight $t^{|w|}$, where $0<t<1/3$, and define the weight of a set of words as the sum of their weights.

Write an admissible word ans a product of \emph{syllables} $x_i^a$, which are maximal blocks of consecutive letters of the same color. Denote
\[
	s = 2t, \qquad \ell = \frac{2t^2}{1-t}, \qquad f = s+\ell.
\]
These are the total weights of sets possible syllables on $x_i$ with $|a|=1$, with $|a|\geqslant 2$, and without restriction, respectively.

Every decrease in generator indices in an admissible word is by $1$ since otherwise two consecutive letters could be interchanged by commutativity, producing a lexicographically smaller sequence of indices.

Write $x=x_i$ and $y=x_{i-1}$. Every word in $\mathcal{W}_i$ has the form $x^au$, where $x^a$ is its first syllable. We shall establish simultaneously the following three upper bound on total weight, uniform in $i$:
\begin{itemize}
	\item $R$ --- for all words in $\mathcal{W}_i$;
	\item $p$ --- for all $u$ containing $x^{\pm 1}$, with fixed $a$ such that $|a|=1$;
	\item $q$ --- for all $u$ containing $x^{\pm 1}$, with fixed $a$ such that $|a|\geqslant 2$.
\end{itemize}
We do this by induction on the maximum allowed number of syllables in $x^a u$. At each step we establish the last two bounds first. Once these are found, the total weight of words in $\mathcal{W}_i$ containing at least two syllables on $x$ is at most $Q=sp+\ell q$. For the remaining words, $u$ is either empty or belongs to $\mathcal{W}_{i-1}$, and hence the total weight is at most $f(1+R)$. Thus the first bound follow once $f(1+R)+Q\leq R$. Accordingly, we set $R = \frac{f+Q}{1-f}$.

To obtain the bounds $p,q$, consider a word $x^a u$ in which $u$ contains another occurrence of $x^{\pm 1}$. We distinguish three cases according to the letters between the first two syllables on $x$. We may independently reverse the signs of all occurrences of any generator by conjugation with a suitable diagonal matrix. This preserves admissibility and weight. Thus we may assume that the first syllables on $x$ and $y$ have positive exponents. In particular, prescribing the sign of a first syllable halves the corresponding weight.

\textsc{Case 1:} there are at least two letters $y^{\pm 1}$ between the first two syllables on $x$. If these letters belong to different syllables, the intervening word belongs to $\mathcal W_{i-1}$ and contains at least two syllables on $y$. Its weight is therefore bounded by $Q$, while the remaining word, beginning with the second syllable on $x$, has weight bounded by $R$. This gives a contribution of at most $QR$.

Otherwise the word has the form $x^a y^b V x^c U$ with $b\geqslant2$, where $V$ involves only generators of indices at most $i-2$. Since $x$ commutes with $V$, the identity $xy^b x=yxy^{b-2}xy$ excludes $c>0$ by lexicographic minimality.

If $V\neq1$, then $V\in\mathcal W_{i-2}$, while $x^cU\in\mathcal W_i$ has negative first exponent. Their respective weights are bounded by $R$ and $R/2$.

If $V=1$ and $c=-1$, then $U$ must be empty, since $xy^b x^{-1}$ commutes with $y$. If $c\leqslant-2$, the weight of possible $U$ is bounded by $1+R+q$.

Altogether, the contribution of this case is at most
\[
	S = QR + \frac{\ell}{2}	\big( R^2+s+\ell(1+R+q) \big).
\]

\textsc{Case 2:} there is exactly one letter $y^{\pm 1}$, and the first two exponents on $x$ have the same sign. The word has the form $x^a yVx^cU$ with $c>0$. As before, the contribution from $V\neq 1$ is at most $sR^2/2$.

Suppose that $V=1$. If $U$ is nonempty, it must begin with $y$, since $yx^cy^{-1}$ commutes with $x$. Moreover, the identities
\[
	xyx^cyx^\varepsilon = y^\varepsilon xy^{1-\varepsilon}x^{c+\varepsilon}y, \qquad \varepsilon=\pm1,
\]
exclude exactly one occurrence of $y^{\pm1}$ between the second and third syllables on $x$.

Thus $U$ is either empty, contains no $x^{\pm1}$, or falls under Case 1 after the syllable $x^c$. Since its first letter, if present, has prescribed sign, its total weight is at most $1+\frac{R+S}{2}$.
The contribution of this case is therefore at most
\[
	A=\frac{s}{2} \bigg( R^2+f \bigg( 1+\frac{R+S}{2} \bigg) \bigg).
\]

\textsc{Case 3:} there is exactly one letter $y^{\pm 1}$, and the first two exponents on $x$ have opposite signs. The word has the form $x^a yVx^cU$ with $c<0$. The identities
\[
	x^2yx^{-1}=y^{-1}xy^2, \qquad xyx^{-2}=y^2x^{-1}y^{-1}
\]
force $a=1$ and $c=-1$.

If $V=1$, then $U$ must be empty, as in Case 1. Otherwise the weights of possible $V$ and $U$ are bounded by $R$ and $1+R+p$, respectively. This gives a contribution of at most
\[
	B=\frac{s^2}{2}\big(1+R(1+R+p)\big).
\]
Since Case 3 is possible only when $|a|=1$, the induction closes provided that
\[
S+A+B\leqslant p,\qquad S+A\leqslant q.
\]

We have thus proved the following.
\begin{lemma} \label{lemma:admissible-words-weight-bounds}
	Let $0<t<1/3$ and $p,q>0$. Put
	\begin{gather*}
		s = 2t, \quad
		\ell = \frac{2t^2}{1-t}, \quad
		f = s+\ell, \quad
		Q = sp+\ell q, \quad
		R = \frac{f+Q}{1-f},
	\shortintertext{and}
		S = QR+\frac{\ell}{2} \big(R^2+s+\ell(1+R+q)\big), \quad
		A = \frac{s}{2} \bigg( R^2+f\bigg( 1+\frac{R+S}{2} \bigg) \bigg), \quad
		B = \frac{s^2}{2} \big( 1+R(1+R+p) \big).
	\end{gather*}
	If $S+A+B\leqslant p$ and $S+A\leqslant q$, then $\sum_{w\in\mathcal W_i}t^{|w|}\leqslant R$ for every $i$.
\end{lemma}

\begin{corollary}
	\label{cor:diam-asymptotic-leading-coeff-lower}
	For all $n,m\geqslant2$,
	\[
		D(n,m)\geqslant \frac{\binom n2\log m-(n-1)\log 2.1}{\log 6.41}.
	\]
\end{corollary}
\begin{proof}
Taking
\[
	t=\frac{100}{641},\qquad p=\frac{9}{10},\qquad q=\frac{7}{10},
\]
direct substitution gives $R < 1.097$, $S+A+B < 0.898$, $S+A < 0.689$. The assertion follows from \cref{lemma:diams-lower-bound-parametric,lemma:admissible-words-weight-bounds}.
\end{proof}

The bounds for the $c_m$ and $C_m$ implied by the result above often admit strengthening, which are summarized in \cref{table:diam-leading-coeff-bounds}. These bounds are fully formalized in Lean, but do not appear to provide much insight due to their computational nature. These bounds grow as $\Theta(\log m)$. More specifically, a variation of \cref{cor:diam-asymptotic-leading-coeff-lower} and a separate argument show that
\begin{equation}
	\crefalias{equation}{inequality}
	\label{eq:diam-asymptotic-lieading-coeffs-limits-bounds}
	\liminf_{m\to\infty} \frac{c_m}{\log m} \geqslant \frac{1}{2\log(317/50)} \approx 0.2707, \qquad
	\limsup_{m\to\infty} \frac{C_m}{\log m} \leqslant \frac{5157905671760816}{2\cdot 19^{12}\cdot \log 19} \approx 0.3957.
\end{equation}
Apart from this growth estimates (which, ignoring the specific constants, are implied by the results in \cite{EllenbergTymoczkoSharpDiameterBound}), two points are worth noting: that the leading coefficient for $m=2$ is strictly between $1/2$ and $1$, and that, despite our best effort, we were unable to show that $c_3 \gneqq 1/2$ (note also that the corresponding diameter values in \cref{table:diameters-bfs} are exactly $\lfloor n^2/2\rfloor$).

\begin{table}[h]
	\centering
	
	\begin{tabular}{r@{\qquad\qquad}l@{\qquad\qquad}l}
		\toprule
		$m$ & Lower bound for $c_m$ & Upper bound for $C_m$ \\
		\midrule
		$m\ge 2$ & $\max\big(1/2,g(m)\big)$ & $\lfloor\log_2 m\rfloor$ \\
		\midrule
		$2$ & $0.5036$ & $373/400 = 0.9325$ \\
		$3$ & $(1/2)^\daggersup$ & $81409/101262 \approx 0.8040$ \\
		$4$ & $0.5036$ & $51/52 \approx 0.9808$ \\
		$5$ & $0.5254$ & $67/72 \approx 0.93056$ \\
		$6$ & $0.5482$ & $123/104 \approx 1.18270$ \\
		$7$ & $0.5696$ & $1007/1008 \approx 0.9990$ \\
		$8$ & $0.5893$ & $31/24 \approx 1.2917$ \\
		$9$ & $0.6074$ & $11/9 \approx 1.2222$ \\
		$10$ & $0.6241$ & $3/2 = 1.5$ \\
		$11$ & $0.6492^\daggersup$ & $6/5 = 1.2$ \\
		$12$ & $0.6727^\daggersup$ & $5/3 \approx 1.6667$ \\
		$13$ & $0.6944^\daggersup$ & $5/4 = 1.25$ \\
		$14$ & $0.7145^\daggersup$ & $7/4 = 1.75$ \\
		$15$ & $0.7331^\daggersup$ & $25/16 = 1.5625$ \\
		$16$ & $0.7506^\daggersup$ & $11/6 \approx 1.8333$ \\
		$17$ & $0.7670^\daggersup$ & $11/8 = 1.375$ \\
		$18$ & $0.7825^\daggersup$ & $4^\daggersup$ \\
		$19$ & $0.7971^\daggersup$ & $7/4 = 1.75$ \\
		$20$ & $0.8110^\daggersup$ & $4^\daggersup$ \\
		$21$ & $0.8242^\daggersup$ & $4^\daggersup$ \\
		$22$ & $0.8368^\daggersup$ & $4^\daggersup$ \\
		$23$ & $0.8489^\daggersup$ & $2$ \\
		\bottomrule
	\end{tabular}
	\caption{\label{table:diam-leading-coeff-bounds}Bounds on $c_m$ and $C_m$, the leading coefficient in the ``fixed $m$'' diameters asymptotic (see \cref{eq:diam-leading-coeff-def}). Here $g(m)=\log m/\big(2\log(317/50)\big)$ (see \cref{eq:diam-asymptotic-lieading-coeffs-limits-bounds}), and $^{\dagger}$ marks the specializations of the general bound in the first row.}
\end{table}

\section*{Acknowledgments}
This work was supported by computing time awarded on the Aphroditi infrastructure of the High Performance Computing and AI Facility of The Cyprus Institute under project ID 353.

The main results of this paper (\cref{sec:main,sec:m-starting}) were obtained during in-depth conversations with ChatGPT~5.6. The Lean formalization was performed by OpenAI's Codex~6.2 and~6.3, and the same goes for most of results in \cref{sec:fixed-m-asymptotics}, as well as the the $^{\dagger}$-marked entries in \cref{table:diameters-bfs}. The calculations for the rest of the values in that table, as well as \cref{table:m_bounds,fig:m-bounds}, were done on the freely available resources provided by Kaggle and Molab, with the heaviest cases computed on a GPU cluster at CyI.

The author is grateful to the CayleyPy community for the useful discussions during the early stages of the project.

\bibliographystyle{amsalpha}
\bibliography{unitriangular_modular.bib}

\end{document}